\documentclass[11pt,reqno]{amsart}
\usepackage[a4paper,margin=2.5cm,top=2.5cm,bottom=2.5cm,centering,headheight=3ex,headsep=4ex,vcentering]{geometry}

\usepackage[T1]{fontenc}
\usepackage{amsmath,amssymb,amsthm,mathtools}
\usepackage{lmodern,fouriernc}
\usepackage{orcidlink}
\usepackage{microtype}

\theoremstyle{plain}
\newtheorem{theorem}{Theorem}[section]
\newtheorem{proposition}[theorem]{Proposition}
\newtheorem{lemma}[theorem]{Lemma}

\newtheorem{conjecture}[theorem]{Conjecture}
\theoremstyle{remark}
\newtheorem{remark}[theorem]{Remark}

\numberwithin{equation}{section}

\newcommand{\M}{\mathcal{M}}
\newcommand{\binomk}[1]{\binom{k}{#1}}

\title[On the Parity Bias of Missing Integers in Overpartition $k$-Tuples]{On the Parity Bias of Missing Integers in Overpartition $k$-Tuples}

\author[G. Kalita]{Gitartha Kalita\, \orcidlink{0009-0004-6073-9584}}
\address[G. Kalita]{Department of Mathematical Sciences, Tezpur University, Napaam, 784028, Assam, India}
\email{gitartha.kalita062000@gmail.com}

\author[M. P. Saikia]{Manjil P. Saikia\,\orcidlink{0000-0002-2997-6731}}
\address[M. P. Saikia]{Mathematical and Physical Sciences Division, School of Arts and Sciences, Ahmedabad University, Navrangpura, Ahmedabad 380009, Gujarat, India}
\email{manjil.saikia@ahduni.edu.in}

\thanks{Corresponding Author: Gitartha Kalita (gitartha.kalita062000@gmail.com).}


\begin{document}

\begin{abstract}
Bhoria, Eyyunni and Santra recently studied the difference $\M(n)$ between the numbers of overpartitions of $n$ with an even and with an odd number of missing integers, and Sarmah and the first author recently obtained congruences for $\M(n)$ modulo $8$, $16$ and $32$. We consider the natural $k$-tuple analogue $\M_k(n)$, whose generating function is the $k$-th power of that of $\M(n)$. 

In this paper we prove some infinite families of congruences modulo powers of $2$ satisfied by $\M_k(n)$. In particular, if $2^\alpha$ is the highest power of $2$ dividing $k$, we determine all positive integers $n$ for which $2^{\alpha+1}$ is the highest power of $2$ dividing $\M_k(n)$. We give two proofs of this result, one by cyclically permuting the colours and the other by using $q$-series. The first proof also leads to congruences modulo $2^{\alpha+3}$ and $2^{\alpha+4}$.
\end{abstract}

\maketitle

\section{Introduction}

A partition $\pi$ of $n$ is a finite non-increasing sequence $\pi_1\geq \pi_2\geq \cdots$ of positive integers that sums to $n$. Recall that an overpartition is a partition where the first occurrence of each distinct part may be overlined \cite{CL04}. A positive integer is called a \emph{missing integer} of $\pi$ if it is less than the largest part of $\pi$ and is not a part of $\pi$. We write $s(\pi)$ for the number of missing integers of an overpartition $\pi$, and $\overline{p}(n,s)$ for the number of overpartitions of $n$ having exactly $s$ missing integers. Here we count an overlined part and the corresponding non-overlined part as the same part size, and put $s(\emptyset)=0$. As usual, we write $(a;q)_\infty=\prod_{j\ge0}(1-aq^j)$. 

Bhoria, Eyyunni and Santra \cite[Corollary~3.2]{BES26} recently proved that
\[
\sum_{n\ge 0}\sum_{s\ge 0} \overline{p}(n,s)\,w^s q^n=\frac{((w-2)q;q)_\infty}{(wq;q)_\infty}.
\]
Let $\M(n)$ be the number of overpartitions of $n$ with an even number of missing integers minus the number of those with an odd number of missing integers. In particular, for $w=-1$ we have
\[
\sum_{n\ge0}\M(n)\,q^n=\frac{(-3q;q)_\infty}{(-q;q)_\infty}.
\]
Bhoria, Eyyunni and Santra \cite{BES26} obtained a few congruences modulo $4$ for $\M(n)$. Very recently, Sarmah and the first author \cite{SK26} have gone further and obtained congruences modulo $8$, $16$ and $32$. We also mention the papers \cite{AB26,DS26}, where related problems are considered.

Suppose now that the parts are allowed to occur in $k$ colours, and that the first occurrence of a part of each colour may be overlined independently. We can ask how many integers are missing in each colour. Here we consider only the parts of the colour in question, so that an integer may be missing in one colour and present in another. For instance, in the pair of overpartitions
\(
\bigl((\overline{4},2,2), (3,\overline{1})\bigr)
\)
the missing integers in the first colour are $1$ and $3$, and the only missing integer in the second colour is $2$. Thus, although all the integers from $1$ to $4$ occur, the total number of missing integers is $3$.

Writing the parts of each colour separately gives an ordered $k$-tuple of overpartitions. So, for an integer $k\ge1$, let us define
\[
\M_k(n):=\sum_{(\pi_1,\dots,\pi_k)}(-1)^{s(\pi_1)+\cdots+s(\pi_k)},
\]
where the summation is over all the $k$-tuples $(\pi_1,\dots,\pi_k)$ of overpartitions such that $|\pi_1|+\cdots+|\pi_k|=n$. In other words, $\M_k(n)$ is the number of such $k$-tuples in which the total number of missing integers is even minus the number of those in which it is odd. Clearly $\M_1(n)=\M(n)$, and we have
\begin{equation}\label{eq:gf}
\sum_{n\ge 0}\M_k(n)\,q^n=\left(\frac{(-3q;q)_\infty}{(-q;q)_\infty}\right)^{k}.
\end{equation}

Notice that permuting the colours does not change the total number of missing integers. In particular, if $k$ is even, we can interchange the first $k/2$ colours with the last $k/2$ colours. A tuple is fixed under this interchange precisely when the two halves are identical. It is therefore natural to ask how the highest power of $2$ dividing $k$ affects the divisibility of $\M_k(n)$, and what part is played by tuples having identical blocks of colours.

Throughout, $\nu_2(x)$ denotes the $2$-adic valuation of $x$, with $\nu_2(0)=+\infty$, and we write $k=2^{\alpha}u$, with $u$ odd and $\alpha=\nu_2(k)\ge 0$. For $N\ge1$, let $\delta(N)=1$ if $N=2a^2$ for some odd $a\ge1$, and $\delta(N)=0$ otherwise. For $m\ge1$ let
\[
r_m(N):=\#\bigl\{(a_1,\dots,a_m)\in\mathbb{Z}_{\ge1}^m:\ a_1^2+\cdots+a_m^2=N\bigr\}.
\]
In particular, $r_1(N)$ is $1$ or $0$ according as $N$ is a square or not. 

Our main results are the following.

\begin{theorem}\label{thm:main1}
Let $k\ge1$ and $\alpha=\nu_2(k)$. For all integers $N\ge1$ and $n\ge0$ we have
\begin{align}
\M_k(N)&\equiv 0 \pmod{2^{\alpha+1}}, \label{eq:t1a}\\
\M_k(8n+5)&\equiv 0 \pmod{2^{\alpha+2}}, \label{eq:t1b}\\
\M_k(4n+3)&\equiv 0 \pmod{2^{\alpha+3}}, \label{eq:t1c}\\
\M_k(8n+6)&\equiv 0 \pmod{2^{\alpha+3}}. \label{eq:t1d}
\end{align}
\end{theorem}

\begin{theorem}\label{thm:main2}
Let $k\ge1$ and $\alpha=\nu_2(k)$. For every $N\equiv 2\pmod 4$ we have
\begin{equation}\label{eq:t2}
\M_k(N)\equiv 2k(k-1)\,r_2(N)\pmod{2^{\alpha+3}}.
\end{equation}
Consequently, if $\alpha\ge1$, then $\M_k(N)\equiv 2^{\alpha+1}\delta(N)\pmod{2^{\alpha+2}}$ for $N\equiv 2\pmod 4$.

In particular, for all $n\ge0$,
\begin{equation}\label{eq:t2b}
\M_k(16n+10)\equiv 0\pmod{2^{\alpha+2}}.
\end{equation}
\end{theorem}

\begin{theorem}\label{thm:main3}
Let $k\ge1$ and $\alpha=\nu_2(k)$. For all integers $n\ge0$ we have
\begin{align}
\M_k(16n+14)&\equiv 0 \pmod{2^{\alpha+4}} &&\text{if } \alpha\ge1, \label{eq:t3a}\\
\M_k(8n+3)&\equiv 0 \pmod{2^{\alpha+4}} &&\text{if } \alpha\ge2. \label{eq:t3b}
\end{align}
\end{theorem}

It turns out that in \eqref{eq:t1c}, \eqref{eq:t1d}, \eqref{eq:t3a} and \eqref{eq:t3b} we can multiply the arguments of $\M_k$ by any power of $4$. This gives us the following results.

\begin{theorem}\label{c1}
Let $k\ge1$ and $\alpha=\nu_2(k)$. For all integers $j\ge1$ and $n\ge0$ we have
\[
\M_k\bigl(4^j(4n+3)\bigr)\equiv0\pmod{2^{\alpha+3}}.
\]
In particular, $\M_k(16n+12)\equiv0\pmod{2^{\alpha+3}}$.
\end{theorem}

\begin{theorem}\label{c2}
Let $k\ge1$ with $\alpha=\nu_2(k)\ge2$. For all integers $j\ge1$ and $n\ge0$ we have
\[
\M_k\bigl(4^j(8n+3)\bigr)\equiv0\pmod{2^{\alpha+4}}.
\]
In particular, $\M_k(32n+12)\equiv0\pmod{2^{\alpha+4}}$.
\end{theorem}

\begin{theorem}\label{c3}
Let $k\ge1$ and $\alpha=\nu_2(k)$. For all integers $j\ge1$ and $n\ge0$ we have
\begin{align}
\M_k\bigl(4^j(8n+6)\bigr)&\equiv0\pmod{2^{\alpha+3}},\label{eq:c3a}\\
\M_k\bigl(4^j(16n+14)\bigr)&\equiv0\pmod{2^{\alpha+4}}\qquad\text{if }\alpha\ge1.\label{eq:c3b}
\end{align}
In particular, $\M_k(32n+24)\equiv0\pmod{2^{\alpha+3}}$.
\end{theorem}

We can also say precisely when the modulus in \eqref{eq:t1a} cannot be increased by a factor of $2$.

\begin{theorem}\label{thm:square}
Let $k\ge1$ and $\alpha=\nu_2(k)$. For every positive integer $N$ we have
\[
\M_k(N)\equiv 2^{\alpha+1}\pmod{2^{\alpha+2}}
\]
if and only if $N$ is a square, or $k$ is even and $N$ is twice a square.
\end{theorem}

Thus, for even $k$, twice a square occurs along with the squares. We shall see that these two possibilities correspond to two different orbit sizes under a cyclic permutation of the colours. Keeping track of the other orbits gives the following result.

\begin{theorem}\label{thm:orbits}
Let $k,N\ge1$ and $\alpha=\nu_2(k)$. Put $\varepsilon_k(N)=-1$ if $N$ is even and $4\nmid k$, and $\varepsilon_k(N)=1$ otherwise. Then
\begin{equation}\label{eq:orbits3}
\M_k(N)\equiv2k\bigl(\varepsilon_k(N)r_1(N)+(k-1)r_2(N)\bigr)
\pmod{2^{\alpha+3}}.
\end{equation}
Moreover, for all $k\ge1$ we have
\begin{multline}\label{eq:orbits4}
\M_k(N)\equiv k\M(N)+4(-1)^N\binomk2r_2(N)
+8\binomk3r_3(N)+16\binomk4r_4(N)\pmod{2^{\alpha+4}}.
\end{multline}
\end{theorem}

Some remarks are in order.
\begin{enumerate}
\item Since $r_1(N)=0$ for $N\equiv2\pmod4$, \eqref{eq:t2} follows at once from \eqref{eq:orbits3}. In \eqref{eq:orbits4} the only overpartition function on the right-hand side is the one for a single colour. Its value modulo $16$ suffices, since $2^\alpha\mid k$.
\item For $k=1$ the method recovers part of \cite{SK26}. The congruence \eqref{eq:master-a} below with $k=1$ is equivalent to \cite[Theorem~2.1]{SK26}, and keeping the cross term in \eqref{eq:cross} gives \cite[Theorem~2.3]{SK26}. The result $\M(4n+2)\equiv0\pmod{16}$ of \cite[Theorem~2.4]{SK26} is stronger than the case $k=1$ of \eqref{eq:t2}, and follows on taking this cross term into account.
\item We checked numerically that, for $\alpha\ge2$, every modulus in Theorems~\ref{thm:main1}--\ref{thm:main3} is best possible. More precisely, for every $k\le 32$ with $\alpha\ge2$, each of \eqref{eq:t1a}--\eqref{eq:t1d}, \eqref{eq:t2}, \eqref{eq:t2b}, \eqref{eq:t3a} and \eqref{eq:t3b} fails modulo the next power of $2$ for some argument at most $30$.
\item Some of the congruences above are special cases of Theorems~\ref{thm:square} and~\ref{thm:orbits}. Since $8n+5$ and $16n+10$ are neither squares nor twice squares, \eqref{eq:t1b} and \eqref{eq:t2b} follow at once from Theorem~\ref{thm:square} and \eqref{eq:t1a}. Similarly, \eqref{eq:t1c} and \eqref{eq:t1d} follow from \eqref{eq:orbits3} (see Remark~\ref{rem:orbits} below), and \eqref{eq:t2} is the case $N\equiv2\pmod4$ of \eqref{eq:orbits3}. We have nevertheless kept the statements of Theorems~\ref{thm:main1} and~\ref{thm:main2} in their present form, since they are proved independently in Section~\ref{sec:proofs} by $q$-series, and the families of congruences are easier to read off in this form.
\end{enumerate}

The paper is organised as follows. In Section~\ref{sec:cyclic} we prove Theorems~\ref{thm:square} and~\ref{thm:orbits} by letting a cyclic permutation of the colours act on $k$-tuples. The proof of Theorem~\ref{thm:square} is purely combinatorial. The proof of Theorem~\ref{thm:orbits} combines the same orbit argument with a $q$-series result of Sarmah and the first author \cite{SK26} for a single colour. In Section~\ref{sec:prelim} we collect the results that are used in Section~\ref{sec:proofs} to prove Theorems~\ref{thm:main1}--\ref{thm:main3}. In Section~\ref{sec:more} we prove Theorems~\ref{c1}--\ref{c3} and give a second proof of Theorem~\ref{thm:square}. We end with a conjecture in Section~\ref{sec:conc}.

\subsection*{AI Disclosure} When \cite{SK26} appeared on the arXiv, the second author immediately realized that techniques similar to his recent paper \cite{MS26} can be used in the setting of the current paper. With this realization, he used Anthropic's Claude Opus 5.5 (with medium effort) to do some preliminary experiments, which resulted in some of the results we have presented here. After this, the second author shared his ideas with the first author who came up with some further results. 

The second author used OpenAI's ChatGPT 6.3 Astra (with high effort) to revise this initial manuscript, to develop some further ideas and computations. In particular, the main ideas in Section \ref{sec:cyclic} as well as  Conjecture~\ref{conj:four} is due to 6.3 Astra. The submitted version of the manuscript was reviewed using Opus 5.5 (with medium effort) which suggested some minor changes only.

The authors take responsibility for the content of this paper.

\section{Proofs of Theorems \ref{thm:square} and \ref{thm:orbits}}\label{sec:cyclic}

Let $\lambda=(\lambda_1,\ldots,\lambda_k)$ be a $k$-tuple of ordinary partitions of size $N\ge1$. We write $\ell(\lambda_i)$ for the number of distinct part sizes in $\lambda_i$ and put
\[
D(\lambda)=\sum_{i=1}^k\ell(\lambda_i)\qquad \text{and} \qquad 
s(\lambda)=\sum_{i=1}^ks(\lambda_i).
\]
For overpartitions, there are two choices for the first occurrence of each distinct part in each colour, and neither choice affects the missing integers. So, on forgetting the overlines, the contribution of $\lambda$ to $\M_k(N)$ is
\begin{equation}\label{eq:weight}
(-1)^{s(\lambda)}2^{D(\lambda)}.
\end{equation}
For $k=1$ this is the observation of Sarmah and the first author \cite[Lemma~3.1]{SK26}.

Write $k=2^\alpha u$, where $u$ is odd. Let us arrange the 
components of $\lambda$ into $2^\alpha$ consecutive blocks, each 
containing $u$ components. Thus, we can write
\[
\lambda=(B_1,B_2,\dots,B_{2^\alpha}),
\]
where $B_i=(\lambda_{(i-1)u+1},\dots,\lambda_{iu})$. Consider the 
cyclic permutation $\sigma$ given by
\[
\sigma(B_1,B_2,\dots,B_{2^\alpha})
=(B_2,B_3,\dots,B_{2^\alpha},B_1).
\]
Clearly $\sigma^{2^\alpha}(\lambda)=\lambda$. Let $t$ be the 
smallest positive integer such that $\sigma^t(\lambda)=\lambda$. 
Then $t$ is precisely the number of distinct tuples in the orbit 
of $\lambda$ under the action of $\sigma$. Since $t\mid 2^\alpha$, 
we have $t=2^j$ for some $0\le j\le\alpha$.

Now, since $\sigma^{2^j}(\lambda)=\lambda$, we have 
$B_i=B_{i+2^j}$, where the indices are taken modulo $2^\alpha$. 
In other words, $\lambda$ is obtained by repeating the first 
$2^j$ blocks exactly $2^{\alpha-j}$ times. Let $D_0$ denote the 
total number of distinct part sizes in the first $2^j$ blocks, 
counted separately in each component. Then, writing 
$D=D(\lambda)$, we have
\(
D=2^{\alpha-j}D_0.
\)
Since $N\ge1$, at least one component of $\lambda$ is non-empty, 
and so $D_0\ge1$. Consequently,
\begin{equation}\label{eq:period}
2^{\alpha-j}\mid D,\qquad D\ge2^{\alpha-j}.
\end{equation}

Finally, observe that permuting the blocks changes neither the 
total number of missing integers nor the total number of distinct 
part sizes. Thus, by \eqref{eq:weight}, each of the $2^j$ tuples 
in the orbit of $\lambda$ makes the same contribution to 
$\M_k(N)$. Hence the total contribution of the orbit is
\(
2^j\cdot(-1)^{s(\lambda)}2^D
=(-1)^{s(\lambda)}2^{j+D}\).

\begin{proof}[First proof of Theorem~\ref{thm:square}]
Put $e=\alpha-j$. By \eqref{eq:period},
\[
j+D\ge\alpha+2^e-e\ge\alpha+1.
\]
This proves \eqref{eq:t1a}. Since $2^e-e=1$ only for $e=0,1$, modulo $2^{\alpha+2}$ only the orbits with $e\in\{0,1\}$ and $D=2^e$ can contribute, and we consider these two cases.

\emph{Case 1.} Let $j=\alpha$ and $D=1$. In this case, just one component is non-empty, and it is of the form $(a^b)$, where $ab=N$. Here $(a^b)$ denotes $b$ parts equal to $a$. There are $d(N)$ such possibilities, where $d(N)$ is the number of positive divisors of $N$. In each orbit there is exactly one tuple with its non-empty component in the first block. Hence there are $u\,d(N)$ orbits.

\emph{Case 2.} Let $j=\alpha-1$ and $D=2$. This case occurs only when $\alpha\ge1$ and $N$ is even. In this case, $D_0=1$, so the two halves of the tuple are identical, and each half contains just one non-empty component. This component has size $N/2$ and is of the form $(a^b)$ with $ab=N/2$. Conversely, every such tuple has period exactly $2^{\alpha-1}$, since in the first half there is only one non-empty block. There are $\frac{k}{2}\,d(N/2)$ such tuples and each orbit has $2^{\alpha-1}$ elements, so there are $u\,d(N/2)$ orbits.

In either case the contribution of each orbit is congruent to $2^{\alpha+1}$ modulo $2^{\alpha+2}$, irrespective of its sign. Since $u$ is odd, we get
\begin{equation}\label{eq:divisor-orbits}
\M_k(N)\equiv 2^{\alpha+1}
\begin{cases}
d(N),&\text{if $k$ is odd},\\
d(N)+d(N/2),&\text{if $k$ is even}
\end{cases}
\pmod{2^{\alpha+2}},
\end{equation}
where $d(N/2)=0$ if $N$ is odd. We know that $d(m)$ is odd if and only if $m$ is a square, and a positive integer cannot be both a square and twice a square. This completes the proof.
\end{proof}

To go further we need the following result of Sarmah and the first author \cite[Theorem~2.2]{SK26} (in another equivalent form). 

\begin{lemma}\cite[Theorem~2.2]{SK26}\label{lem:single}
For $n\ge1$ put $h(n)=\M(n)/2$. Then
\[
h(n)\equiv(-1)^{n-1}r_1(n)\pmod4.
\]
\end{lemma}

\begin{proof}[Proof of Theorem~\ref{thm:orbits}]
We first prove \eqref{eq:orbits4}. Let $m$ be the number of non-empty components of $\lambda$. As in \eqref{eq:period}, $2^{\alpha-j}\mid m$, so that $j\ge\alpha-\nu_2(m)$, and clearly $D\ge m$. Thus
\(
j+D\ge\alpha+m-\nu_2(m).
\)
For $m\ge5$ we have $m-\nu_2(m)\ge4$. Hence only the tuples with at most four non-empty components need to be considered.

For fixed $m$ we can choose the non-empty components in $\binom km$ ways. Summing over their sizes, we get the contribution
\begin{equation}\label{eq:nonempty}
2^m\binom km C_m(N),\qquad
C_m(N)=\sum_{\substack{n_1+\cdots+n_m=N\\n_i\ge1}}
h(n_1)\cdots h(n_m).
\end{equation}
For $m=1$ this gives $k\M(N)$. To deal with the other three cases, let $b(n)=(-1)^{n-1}r_1(n)$. By Lemma~\ref{lem:single}, $h(n)=b(n)+4c(n)$ for some integer $c(n)$.

For $m=2$ we need a congruence modulo $8$. The two sums involving one factor $c$ are equal on interchanging the entries. Thus
\[
C_2(N)\equiv\sum_{a=1}^{N-1}b(a)b(N-a)
       +8\sum_{a=1}^{N-1}b(a)c(N-a)\pmod{16},
\]
and hence
\[
C_2(N)\equiv\sum_{a=1}^{N-1}b(a)b(N-a)=(-1)^N r_2(N)\pmod8.
\]
For $m=3,4$ we immediately get
\[
C_3(N)\equiv r_3(N)\pmod2,\qquad
C_4(N)\equiv(-1)^Nr_4(N)\pmod4.
\]
In the last congruence the sign may be dropped, since for odd $N$ the representations occur in pairs under the interchange of the first two entries with the last two. 

Now $m\binom km=k\binom{k-1}{m-1}$ gives us
\[
\nu_2\Bigl(4\binomk2\Bigr)\ge\alpha+1,\quad
\nu_2\Bigl(8\binomk3\Bigr)\ge\alpha+3,\quad
\nu_2\Bigl(16\binomk4\Bigr)\ge\alpha+2.
\]
Consequently, replacing each $C_m(N)$ in \eqref{eq:nonempty} by the residue found above changes the contribution by a multiple of $2^{\alpha+4}$. Adding the four contributions proves \eqref{eq:orbits4}.

We now work modulo $2^{\alpha+3}$. The term with $m=3$ vanishes. For $m=2$ we can again drop the sign, since $r_2(N)$ is even for odd $N$. By Lemma~\ref{lem:single}, the term with $m=1$ is congruent to $2k(-1)^{N-1}r_1(N)$.

It remains to consider $m=4$. Here $2^{\alpha-j}\mid4$ and $D\ge4$, so that $j+D\le\alpha+2$ is possible only when $j=\alpha-2$ and $D=4$. This requires $4\mid k$ and $4\mid N$. The tuple consists of four identical quarters, each with exactly one non-empty component of size $N/4$. As in Case~2 of the first proof of Theorem~\ref{thm:square}, there are $u\,d(N/4)$ such orbits. Since each sign is repeated four times, each orbit contributes $2^{\alpha+2}$. Thus their total contribution is zero modulo $2^{\alpha+3}$ unless $N$ is an even square and $4\mid k$, in which case it is congruent to $4k$. In this case the term $-2k$ coming from $m=1$ becomes $2k$. This gives the sign $\varepsilon_k(N)$ in \eqref{eq:orbits3}.
\end{proof}

\begin{remark}\label{rem:orbits}
    In particular, if $N$ is neither a square nor a sum of two positive squares, then \eqref{eq:orbits3} gives
\[
\M_k(N)\equiv0\pmod{2^{\alpha+3}}.
\]
This gives another proof of \eqref{eq:t1c} and \eqref{eq:t1d}, since neither $4n+3$ nor $8n+6$ can be written in either of these ways.
\end{remark}

\begin{remark}
The orbit argument is essential for Theorem~\ref{thm:square} and for the terms with $m=4$ in the proof of \eqref{eq:orbits3}, but the reduction to $m\le4$ in the proof of \eqref{eq:orbits4} does not need it. Indeed, the tuples with exactly $m$ non-empty components contribute $2^m\binom kmC_m(N)$ by \eqref{eq:nonempty}, and the identity $m\binom km=k\binom{k-1}{m-1}$ gives
\[
\nu_2\Bigl(2^m\binom km\Bigr)\ge\alpha+m-\nu_2(m),
\]
which is at least $\alpha+4$ for $m\ge5$. In this form, the proof of \eqref{eq:orbits4} is simply the expansion of $\bigl(1+2\sum_{n\ge1}h(n)q^n\bigr)^k$, and it is a $q$-series argument rather than a combinatorial one, since it relies on Lemma~\ref{lem:single}.
\end{remark}

\section{Preliminaries}\label{sec:prelim}

We write $f_k:=(q^k;q^k)_\infty$ and use Ramanujan's theta function
\[
\varphi(q):=\sum_{n=-\infty}^{\infty}q^{n^2}=1+2\sum_{n\ge1}q^{n^2},\qquad \varphi(-q)=\frac{f_1^2}{f_2}
\]
(see \cite[Eq.~(1.5.8)]{Hir17}). We also set
\[
A(q):=\sum_{n\ge1}(-1)^nq^{n^2},\qquad
B(q):=\sum_{n\ge1}\frac{q^n}{1-q^n}=\sum_{N\ge1}d(N)q^N,
\]
and
\[
P(q):=\prod_{n\ge1}\Bigl(1+\frac{4q^n}{1-q^n}\Bigr),
\]
where $d(N)$ is the number of positive divisors of $N$. Thus $\varphi(-q)=1+2A(q)$. 

Since $a\equiv a^2\pmod 2$, the sign attached to a representation $N=a_1^2+\cdots+a_m^2$ in $A(q)^m$ is $(-1)^{a_1+\cdots+a_m}=(-1)^N$. Hence
\begin{equation}\label{eq:Am}
A(q)^m=\sum_{N\ge1}(-1)^N r_m(N)\,q^N.
\end{equation}
 We also use the fact that $d(N)$ is odd if and only if $N$ is a perfect square.

\begin{lemma}\label{lem:factor}
We have
\[
\sum_{n\ge0}\M_k(n)\,q^n=\varphi(-q)^k\,P(q)^k.
\]
\end{lemma}

\begin{proof}
Writing $1+3q^n=(1-q^n)+4q^n=(1-q^n)\bigl(1+\tfrac{4q^n}{1-q^n}\bigr)$, we obtain $(-3q;q)_\infty=f_1P(q)$. By Euler's identity $(-q;q)_\infty=f_2/f_1$, we have
\[
\frac{(-3q;q)_\infty}{(-q;q)_\infty}=\frac{f_1^2}{f_2}\,P(q)=\varphi(-q)P(q).
\]
The claim follows from \eqref{eq:gf}.
\end{proof}

We use the following elementary fact.

\begin{lemma}\cite[Lemma 2.4]{MS26}\label{lem:binom}
Let $e$ be a positive integer and $m\ge1$. Then $\nu_2\binom{e}{m}\ge\nu_2(e)-\nu_2(m)$.
\end{lemma}

Applying Lemma~\ref{lem:binom} with $e=k$, and also using $\nu_2\binom km\ge0$, we get
\begin{equation}\label{eq:vals}
\nu_2\binom k2\ge\alpha-1,\qquad \nu_2\binom k3\ge\alpha,\qquad \nu_2\binom k4\ge\max(0,\alpha-2).
\end{equation}
Moreover, $\nu_2\binom k2=\alpha-1$ if $\alpha\ge1$ (since $k-1$ is then odd). Also, $\nu_2\binom k3=\alpha$ if $\alpha\ge2$, since then $\nu_2\bigl(k(k-1)(k-2)/6\bigr)=\alpha+0+1-1$.

\begin{proposition}\label{prop:master}
Let $k\ge1$ and $\alpha=\nu_2(k)$, and write $A=A(q)$ and $B=B(q)$. Then we have
\begin{equation}\label{eq:master-a}
\sum_{n\ge0}\M_k(n)q^n\equiv 1+2kA+4\binomk2A^2+16\binomk4A^4+4kB\pmod{2^{\alpha+3}}.
\end{equation}
Moreover, when $k$ is even, we have
\begin{multline}\label{eq:master-b}
\sum_{n\ge0}\M_k(n)q^n\equiv 1+2kA+4\binomk2A^2+8\binomk3A^3+16\binomk4A^4\\
+4kB+16\binomk2B(q^2)\pmod{2^{\alpha+4}}.
\end{multline}
\end{proposition}

\begin{proof}
By Lemma~\ref{lem:factor}, the generating function of $\M_k(n)$ is $\varphi(-q)^kP(q)^k$. We first expand $\varphi(-q)^k$. Since $\varphi(-q)=1+2A$, we have
\[
\varphi(-q)^k=(1+2A)^k=\sum_{m=0}^{k}\binom km2^mA^m.
\]
By Lemma~\ref{lem:binom}, for $m\ge1$ the $m$-th term has $2$-adic valuation at least $m+\max(0,\alpha-\nu_2(m))$. For $m=1,2,3,4$ this gives the lower bounds $\alpha+1$, $\alpha+1$, $\alpha+3$ and $\alpha+2$, respectively. For $m\ge5$ we have $m-\nu_2(m)\ge4$, so these terms have valuation at least $\alpha+4$. Hence
\begin{align}
\varphi(-q)^k&\equiv1+2kA+4\binomk2A^2+16\binomk4A^4 \pmod{2^{\alpha+3}},\label{eq:theta3}\\
\varphi(-q)^k&\equiv1+2kA+4\binomk2A^2+8\binomk3A^3+16\binomk4A^4 \pmod{2^{\alpha+4}}.\label{eq:theta4}
\end{align}
In particular, $U:=\varphi(-q)^k-1\equiv0\pmod{2^{\alpha+1}}$.

Next, put $x_n:=q^n/(1-q^n)\in\mathbb{Z}[[q]]$. Expanding the product,
\[
P(q)=\prod_{n\ge1}(1+4x_n)=1+4\sum_{n\ge1}x_n+16\sum_{1\le m<n}x_mx_n+\cdots=1+4Y,
\]
where $Y=B+4E$ for some $E\in\mathbb{Z}[[q]]$. Then
\[
P(q)^k=\sum_{m=0}^{k}\binom km4^mY^m.
\]
By Lemma~\ref{lem:binom}, for $m\ge1$ the $m$-th term has valuation at least $2m+\max(0,\alpha-\nu_2(m))$. This equals $\alpha+2$ for $m=1$, is at least $\alpha+3$ for $m=2$, and is at least $\alpha+5$ for $m\ge3$ (because $2m-\nu_2(m)\ge5$ for $m\ge3$). Moreover $4kY=4kB+16kE$, and $\nu_2(16k)=\alpha+4$. Also $\nu_2\bigl(16\binom k2\bigr)\ge\alpha+3$, and $Y^2\equiv B^2\equiv B(q^2)\pmod 2$. Therefore
\begin{equation}\label{eq:Pk}
P(q)^k\equiv1+4kB\pmod{2^{\alpha+3}},\qquad P(q)^k\equiv1+4kB+16\binomk2B(q^2)\pmod{2^{\alpha+4}},
\end{equation}
and $V:=P(q)^k-1\equiv0\pmod{2^{\alpha+2}}$.

Now, by Lemma~\ref{lem:factor},
\begin{equation}\label{eq:cross}
\sum_{n\ge0}\M_k(n)q^n=(1+U)(1+V)=1+U+V+UV,
\end{equation}
and $UV\equiv0\pmod{2^{2\alpha+3}}$. Since $2\alpha+3\ge\alpha+3$, \eqref{eq:theta3} and \eqref{eq:Pk} give \eqref{eq:master-a}. If $\alpha\ge1$, then $2\alpha+3\ge\alpha+4$, and \eqref{eq:theta4} and \eqref{eq:Pk} give \eqref{eq:master-b}.
\end{proof}

By \eqref{eq:Am}, comparing coefficients of $q^N$ ($N\ge1$) in \eqref{eq:master-a} gives
\begin{equation}\label{eq:coef-a}
\M_k(N)\equiv(-1)^N\Bigl(2k\,r_1(N)+4\binomk2r_2(N)+16\binomk4r_4(N)\Bigr)+4k\,d(N)\pmod{2^{\alpha+3}}.
\end{equation}
If $\alpha\ge1$, then \eqref{eq:master-b} gives
\begin{multline}\label{eq:coef-b}
\M_k(N)\equiv(-1)^N\Bigl(2k\,r_1(N)+4\binomk2r_2(N)+8\binomk3r_3(N)+16\binomk4r_4(N)\Bigr)\\
+4k\,d(N)+16\binomk2d(N/2)\pmod{2^{\alpha+4}},
\end{multline}
where $d(N/2):=0$ for odd $N$.

We also need some counting facts about representations by sums of squares. Parts (a)--(c) below are due to Maity and the second author \cite[Lemma 2.6]{MS26}.

\begin{lemma}\label{lem:squares}
Let $N\ge1$.
\begin{enumerate}
\item[(a)] If $N\equiv3\pmod4$, then $r_1(N)=r_2(N)=0$ and $4\mid r_4(N)$.
\item[(b)] If $N\equiv2\pmod4$, then $r_2(N)\equiv\delta(N)\pmod2$.
\item[(c)] If $N\equiv6\pmod8$, then $r_1(N)=r_2(N)=0$, $4\mid r_4(N)$, and $r_3(N)\equiv r_3(N/2)\pmod2$.
\item[(d)] If $N\equiv5\pmod8$, then $r_1(N)=0$ and $r_2(N)$ is even.
\item[(e)] If $N\equiv2\pmod4$, then $r_1(N)=0$ and $r_4(N)$ is even.
\item[(f)] If $N\equiv7\pmod8$, then $r_3(N)=0$.
\end{enumerate}
\end{lemma}

\begin{proof}
We only prove parts (d)--(f). Recall that squares are congruent to $0$ or $1$ modulo $4$, and to $0$, $1$ or $4$ modulo $8$.

(d) Since $5$ is not a square modulo $8$, we have $r_1(N)=0$. 

If $(a,b)$ is counted by $r_2(N)$, then so is $(b,a)$, and $(a,b)\ne(b,a)$ because $a=b$ would give $N=2a^2$, which is even, and hence $r_2(N)$ is even.

(e) Suppose $N\equiv2\pmod4$. Then $N$ is not a square, as squares are $\equiv0,1\pmod4$, and $r_1(N)=0$. 

If $N=a_1^2+a_2^2+a_3^2+a_4^2$, then modulo $4$ the right side equals the number of odd $a_j$ which is $2$. The two odd $a_j$ can be in any of $\binom42=6$ pairs of positions, and by symmetry each pair of positions occurs for the same number of representations. So $r_4(N)$ is a multiple of $6$, hence even.

(f) A sum of three numbers from $\{0,1,4\}$ is congruent modulo $8$ to one of $0,1,2,3,4,5,6$. So $r_3(N)=0$.
\end{proof}

We can now finish the discussion of the case $k=1$ mentioned in the introduction. In the notation of the proof of Proposition~\ref{prop:master}, for $k=1$ we have $U=2A$ and $V\equiv4B\pmod{16}$. Since $B\equiv A\pmod2$, we get $UV\equiv8A^2\pmod{16}$. Thus, by \eqref{eq:cross} and \eqref{eq:Am}, for $N\ge1$,
\[
\M(N)\equiv 2(-1)^Nr_1(N)+4d(N)+8r_2(N)\pmod{16}.
\]
If $N=2m$ with $m$ odd, then $r_1(N)=0$ and $d(N)=2d(m)$. By Lemma~\ref{lem:squares}(b), $r_2(N)$ is odd if and only if $m$ is a square, that is, if and only if $d(m)$ is odd. Hence $\M(4n+2)\equiv0\pmod{16}$, as noted in the introduction.

We need one more lemma, on the parity of $r_3(N)$ for $N\equiv3\pmod8$.

\begin{lemma}\label{lem:r3}
Let $N\ge1$ with $N\equiv3\pmod8$. Then $d(N)$ is even, and $r_3(N)\equiv d(N)/2\pmod 2$.
\end{lemma}

\begin{proof}
As $N\equiv3\pmod4$, $N$ is not a square and so $d(N)$ is even. 

Now, let $T(q):=\sum_{n\ge1}q^{n^2}$. Then $T^3=\sum_{N\ge1}r_3(N)q^N$. Modulo $2$ we have $T^2\equiv T(q^2)$, and therefore $T^3\equiv T(q)T(q^2)\pmod 2$. Hence $r_3(N)\equiv R(N)\pmod2$, where
\[
R(N):=\#\{(a,b)\in\mathbb{Z}_{\ge1}^2:\ a^2+2b^2=N\}.
\]
Let $\rho(N)$ be the number of $(x,y)\in\mathbb{Z}^2$ with $x^2+2y^2=N$. If $N\equiv3\pmod8$, every such solution has $x$ and $y$ odd, so $xy\ne0$, and $R(N)=\rho(N)/4$. 

By Dirichlet's classical formula (see \cite[Theorem 2]{Hir05}), we have
\[
\rho(N)=2\sum_{d\mid N}\Bigl(\frac{-8}{d}\Bigr),
\]
where $\bigl(\frac{-8}{d}\bigr)=1$ for $d\equiv1,3\pmod8$ and $-1$ for $d\equiv5,7\pmod8$. Let $D^-$ be the number of divisors $d$ of $N$ with $d\equiv5,7\pmod8$. Then
\[
R(N)=\frac12\bigl(d(N)-2D^-\bigr)=\frac{d(N)}{2}-D^-.
\]

It now remains to show that $D^-$ is even. Since $N\equiv3\pmod 8$ and $5\cdot 5\equiv 1 \pmod 8$, the involution $d\mapsto N/d$ sends divisors $d\equiv5\pmod8$ to divisors $\equiv 3\cdot5\equiv7\pmod8$, and vice versa. So it preserves the set of divisors counted by $D^-$; it has no fixed point, because $N$ is not a square, and hence $D^-$ is even.
\end{proof}

\section{Proofs of Theorems~\ref{thm:main1}--\ref{thm:main3}}\label{sec:proofs}

\begin{proof}[Proof of Theorem~\ref{thm:main1}]
We use \eqref{eq:coef-a}. By \eqref{eq:vals}, the valuations of the coefficients satisfy
\begin{equation}\label{eq:coefvals}
\nu_2(2k)=\alpha+1,\quad \nu_2\Bigl(4\binomk2\Bigr)\ge\alpha+1,\quad \nu_2\Bigl(16\binomk4\Bigr)\ge\alpha+2,\quad \nu_2(4k)=\alpha+2.
\end{equation}

\emph{Proof of \eqref{eq:t1a}.} Every term on the right-hand side of \eqref{eq:coef-a} is divisible by $2^{\alpha+1}$.

\emph{Proof of \eqref{eq:t1b}.} Modulo $2^{\alpha+2}$, \eqref{eq:coef-a} and \eqref{eq:coefvals} reduce to
\[
\M_k(N)\equiv(-1)^N\Bigl(2k\,r_1(N)+4\binomk2r_2(N)\Bigr)\pmod{2^{\alpha+2}}.
\]
For $N\equiv5\pmod 8$, Lemma~\ref{lem:squares}(d) gives $r_1(N)=0$ and $2\mid r_2(N)$. Since $\nu_2\bigl(4\binom k2\bigr)\ge\alpha+1$, the right-hand side vanishes modulo $2^{\alpha+2}$.

\emph{Proof of \eqref{eq:t1c}.} Let $N\equiv3\pmod4$. By Lemma~\ref{lem:squares}(a), $r_1(N)=r_2(N)=0$ and $4\mid r_4(N)$, so $\nu_2\bigl(16\binom k4r_4(N)\bigr)\ge\alpha+4$. Since $N$ is not a square, $d(N)$ is even, and so $\nu_2(4k\,d(N))\ge\alpha+3$. Thus every term in \eqref{eq:coef-a} vanishes modulo $2^{\alpha+3}$.

\emph{Proof of \eqref{eq:t1d}.} Let $N\equiv6\pmod8$. By Lemma~\ref{lem:squares}(c), $r_1(N)=r_2(N)=0$ and $4\mid r_4(N)$, and $d(N)$ is even because $N\equiv2\pmod4$ is not a square. The argument is now the same as for \eqref{eq:t1c}.
\end{proof}

\begin{proof}[Proof of Theorem~\ref{thm:main2}]
Let $N\equiv2\pmod4$. By Lemma~\ref{lem:squares}(e), $r_1(N)=0$ and $r_4(N)$ is even, so by \eqref{eq:coefvals} we have $\nu_2\bigl(16\binom k4r_4(N)\bigr)\ge\alpha+3$. Also, $N$ is not a square, so $d(N)$ is even and $\nu_2(4k\,d(N))\ge\alpha+3$. Since $N$ is even, \eqref{eq:coef-a} becomes
\[
\M_k(N)\equiv4\binomk2r_2(N)=2k(k-1)\,r_2(N)\pmod{2^{\alpha+3}},
\]
which is \eqref{eq:t2}.

Now let $\alpha\ge1$. Then $2k(k-1)=2^{\alpha+1}u(k-1)$ with $u(k-1)$ odd. By Lemma~\ref{lem:squares}(b), $r_2(N)\equiv\delta(N)\pmod 2$, so
\[
\M_k(N)\equiv2^{\alpha+1}u(k-1)\,r_2(N)\equiv2^{\alpha+1}\delta(N)\pmod{2^{\alpha+2}}.
\]
If $\alpha=0$, then $k-1$ is even, so $2k(k-1)r_2(N)\equiv0\pmod 4$, and \eqref{eq:t2} gives $\M_k(N)\equiv0\pmod{2^{\alpha+2}}$ for every $N\equiv2\pmod4$. In particular, \eqref{eq:t2b} holds when $\alpha=0$.

Finally, let $\alpha\ge1$. If $a$ is odd then $a^2\equiv1\pmod8$, so $2a^2\equiv2\pmod{16}$. Hence $\delta(16n+10)=0$, which gives \eqref{eq:t2b} in this case as well.
\end{proof}

\begin{proof}[Proof of Theorem~\ref{thm:main3}]
Let $\alpha\ge1$, so that \eqref{eq:coef-b} holds. In addition to \eqref{eq:coefvals}, we have
\[
\nu_2\Bigl(8\binomk3\Bigr)\ge\alpha+3,\qquad\nu_2\Bigl(16\binomk2\Bigr)=\alpha+3.
\]

\emph{Proof of \eqref{eq:t3a}.} Let $N\equiv14\pmod{16}$ and write $N=2m$, where $m\equiv7\pmod8$. We check each term of \eqref{eq:coef-b} modulo $2^{\alpha+4}$.
\begin{itemize}
\item By Lemma~\ref{lem:squares}(c), $r_1(N)=r_2(N)=0$ and $4\mid r_4(N)$. Hence $\nu_2\bigl(16\binom k4r_4(N)\bigr)\ge\alpha+4$.
\item By Lemma~\ref{lem:squares}(c) and (f), $r_3(N)\equiv r_3(m)=0\pmod2$. Hence $\nu_2\bigl(8\binom k3r_3(N)\bigr)\ge\alpha+4$.
\item Since $m$ is odd and not a square, $d(m)$ is even and $d(N)=2d(m)\equiv0\pmod4$. Hence $\nu_2(4k\,d(N))\ge\alpha+4$.
\item Finally, $d(N/2)=d(m)$ is even as noted above, and so $16\binom k2d(N/2)$ is divisible by $2^{\alpha+4}$.
\end{itemize}
Thus all the terms on the right-hand side of \eqref{eq:coef-b} are $0$ modulo $2^{\alpha+4}$, which proves \eqref{eq:t3a}.

\emph{Proof of \eqref{eq:t3b}.} Now suppose that $\alpha\ge2$ and $N\equiv3\pmod8$. Again $r_1(N)=r_2(N)=0$ and $4\mid r_4(N)$, this time by Lemma~\ref{lem:squares}(a). As before, the term with $r_4(N)$ is $0$ modulo $2^{\alpha+4}$. Since $N$ is odd, we have $d(N/2)=0$ and $(-1)^N=-1$. So \eqref{eq:coef-b} reduces to
\[
\M_k(N)\equiv-8\binomk3r_3(N)+4k\,d(N)\pmod{2^{\alpha+4}}.
\]
For $\alpha\ge2$ we know that $\nu_2\binom k3=\alpha$. So we can write $8\binom k3=2^{\alpha+3}v$ and $4k=2^{\alpha+2}u$, where $v$ and $u$ are odd. Also, $d(N)$ is even by Lemma~\ref{lem:r3}. Therefore
\[
\M_k(N)\equiv2^{\alpha+3}\Bigl(u\,\frac{d(N)}{2}-v\,r_3(N)\Bigr)\pmod{2^{\alpha+4}}.
\]
Again, by Lemma~\ref{lem:r3}, $r_3(N)$ and $d(N)/2$ have the same parity. As $u$ and $v$ are odd, the number $u\,d(N)/2-v\,r_3(N)$ is even. This proves \eqref{eq:t3b}.
\end{proof}

\section{Proofs of Theorems~\ref{c1}--\ref{thm:square}}\label{sec:more}

We first make the following observation.

\begin{lemma}\label{lem:scale}
Let $m\ge1$ and $j\ge0$. Then
\[
r_i(4^jm)=r_i(m)\qquad (i=1,2,3).
\]
Moreover, if $r_1(m)=r_2(m)=0$, then $4\mid r_4(4^jm)$.
\end{lemma}

\begin{proof}
Since squares are congruent to $0$ or $1$ modulo $4$, in a representation of $4m$ as a sum of at most three squares all the entries must be even. Dividing each entry by $2$ gives a representation of $m$, and conversely. Repeating this $j$ times gives the first assertion.

Now let $N=4^jm$ and suppose that $r_1(m)=r_2(m)=0$. Then $r_1(N)=r_2(N)=0$. Consider the four cyclic permutations of a representation of $N$ by four squares. Unless they are all distinct, the representation must be of the form $(a,b,a,b)$. But then
\[
N=2a^2+2b^2=(a+b)^2+(a-b)^2.
\]
If $a=b$, then $N$ is a square, and if $a\ne b$, then $(a+b,|a-b|)$ is counted by $r_2(N)$. Both are impossible. Hence the representations occur in sets of four.
\end{proof}

\begin{proof}[Proof of Theorem~\ref{c1}]
Let $N=4^jm$, where $m=4n+3$. By Lemmas~\ref{lem:squares}(a) and~\ref{lem:scale}, we have $r_1(N)=r_2(N)=0$ and $4\mid r_4(N)$. So \eqref{eq:coef-a} reduces to
\[
\M_k(N)\equiv 16\binomk4r_4(N)+4k\,d(N)\pmod{2^{\alpha+3}}.
\]
By \eqref{eq:coefvals}, the first term is divisible by $2^{\alpha+4}$. Since $N$ is not a square, $d(N)$ is even and the second term is divisible by $2^{\alpha+3}$. This proves the result.
\end{proof}

\begin{proof}[Proof of Theorem~\ref{c2}]
Let $N=4^jm$, where $m=8n+3$ and $j\ge1$. As in the proof of Theorem~\ref{c1}, we have $r_1(N)=r_2(N)=0$ and $4\mid r_4(N)$. Moreover, since $m$ is odd,
\[
d(N)=(2j+1)d(m),\qquad d(N/2)=2j\,d(m).
\]
So $d(N/2)$ is even. Since $N$ is even, $(-1)^N=1$. By \eqref{eq:coefvals}, the term with $r_4(N)$ in \eqref{eq:coef-b} is divisible by $2^{\alpha+4}$, and since $\nu_2\bigl(16\binom k2\bigr)=\alpha+3$ (see the proof of Theorem~\ref{thm:main3}), so is the term with $d(N/2)$. Hence \eqref{eq:coef-b} gives
\[
\M_k(N)\equiv 8\binomk3r_3(N)+4k\,d(N)\pmod{2^{\alpha+4}}.
\]
Since $\alpha\ge2$, we can write $8\binomk3=2^{\alpha+3}v$ and $4k=2^{\alpha+2}u$ with $u$ and $v$ odd. Thus
\[
\M_k(N)\equiv 2^{\alpha+3}\Bigl(v\,r_3(N)+u\,\frac{d(N)}2\Bigr)\pmod{2^{\alpha+4}}.
\]
Now by Lemmas~\ref{lem:scale} and~\ref{lem:r3},
\[
r_3(N)=r_3(m)\equiv\frac{d(m)}2\equiv\frac{d(N)}2\pmod2,
\]
where the last congruence follows since $2j+1$ is odd. As $u$ and $v$ are odd, the result follows.
\end{proof}

\begin{proof}[Proof of Theorem~\ref{c3}]
Let $N=4^jm$, where $m=8n+6$. By Lemma~\ref{lem:squares}(c), $r_1(m)=r_2(m)=0$. Hence, by Lemma~\ref{lem:scale}, $r_1(N)=r_2(N)=0$ and $4\mid r_4(N)$. Moreover, $N$ is not a square, since $\nu_2(N)=2j+1$ is odd, and so $d(N)$ is even. The proof of \eqref{eq:c3a} is now the same as that of Theorem~\ref{c1}.

For \eqref{eq:c3b}, let $\alpha\ge1$ and $N=4^jm$, where now $m=16n+14$. Since $m\equiv6\pmod8$, the conclusions of the previous paragraph still hold. Write $m=2t$, where $t=8n+7$. By Lemmas~\ref{lem:scale} and~\ref{lem:squares}(c), (f),
\[
r_3(N)=r_3(m)\equiv r_3(t)=0\pmod2.
\]
Also $t$ is odd and is not a square. Hence $d(t)$ is even and
\[
d(N)=(2j+2)d(t)\equiv0\pmod4,\qquad
d(N/2)=(2j+1)d(t)\equiv0\pmod2.
\]
Thus, as in the proof of \eqref{eq:t3a}, every term on the right-hand side of \eqref{eq:coef-b} is divisible by $2^{\alpha+4}$.
\end{proof}

\begin{proof}[Second proof of Theorem~\ref{thm:square}]
Modulo $2^{\alpha+2}$, \eqref{eq:coef-a} and \eqref{eq:coefvals} give
\begin{align*}
\M_k(N)&\equiv(-1)^N\Bigl(2k\,r_1(N)+4\binomk2r_2(N)\Bigr)\\
&\equiv 2^{\alpha+1}\bigl(r_1(N)+(k-1)r_2(N)\bigr)\pmod{2^{\alpha+2}},
\end{align*}
since $(-1)^Nu$ is odd. Hence $\M_k(N)\equiv2^{\alpha+1}\pmod{2^{\alpha+2}}$ if and only if $r_1(N)+(k-1)r_2(N)$ is odd.

Clearly $r_1(N)=1$ if $N$ is a square, and is $0$ otherwise. As in the proof of Lemma~\ref{lem:squares}(d), interchanging the two entries shows that $r_2(N)$ is odd if and only if $N=2a^2$ for some positive integer $a$.

If $k$ is odd, then $(k-1)r_2(N)$ is even, and so $r_1(N)+(k-1)r_2(N)$ is odd if and only if $N$ is a square. If $k$ is even, then $k-1$ is odd, and $r_1(N)+(k-1)r_2(N)$ is odd if and only if exactly one of $r_1(N)$ and $r_2(N)$ is odd. Since $\nu_2(a^2)$ is even for any $a$ and hence $\nu_2(2a^2)$ is odd, $N$ cannot be both a square and twice a square. So in this case $r_1(N)+(k-1)r_2(N)$ is odd if and only if $N$ is a square or twice a square. This proves the result.
\end{proof}

\section{Concluding Remarks}\label{sec:conc}

In view of Theorems~\ref{c1}--\ref{c3}, it is natural to compare $\M_k(4N)$ and $\M_k(N)$. We have the following conjecture.

\begin{conjecture}\label{conj:four}
Let $k,N\ge1$. If $k\equiv1\pmod4$ and $N\equiv3,5\pmod8$, then
\[
\M_k(4N)\equiv\M_k(N)\pmod{32}.
\]
If $k\equiv4\pmod8$ and $N\equiv5\pmod8$, then
\[
\M_k(4N)\equiv\M_k(N)\pmod{128}.
\]
\end{conjecture}

For $N\equiv3\pmod8$ and $4\mid k$, \eqref{eq:orbits4} and Lemma~\ref{lem:squares}(a) give
\[
\M_k(N)\equiv k\M(N)+8\binomk3r_3(N)\pmod{2^{\alpha+4}}.
\]
Can one explain the cancellation of these two terms by an involution, in the spirit of \cite{AB26,SK26}? This would give a combinatorial proof of \eqref{eq:t3b}.

It would also be interesting to study the total number of missing integers modulo $h>2$ by taking $w$ to be an $h$-th root of unity in the $k$-th power of the product in \cite{BES26}.

\subsection*{Declarations} The authors make the following declarations.
\begin{enumerate}
    \item The authors declare no conflicts of interest.
    \item The authors have no relevant financial or non-financial interests to disclose.
    \item There are no datasets associated with this study.
    \item All authors contributed to the proofs and to the final writing of the manuscript.
    \item All authors read and approved the final manuscript.
\end{enumerate}

\end{document}